\documentclass{amsart} % AMS math article
\usepackage{amsmath,amssymb,amsthm, tikz} 
\usetikzlibrary{arrows.meta}% formulas, mathematical symbols, theorems, etc.
\usepackage{tikz}
\usetikzlibrary{arrows.meta, positioning}
\usepackage{graphicx} % for graphics
\usepackage{enumerate}
\usepackage{color}
\usepackage[hmargin=0.94in,vmargin=0.94in,includehead]{geometry}
\usepackage{hyperref} % for links

\newcommand{\qua}{\hskip 0.4em \ignorespaces}
\def\arxiv#1{\relax\ifhmode\unskip\qua\fi
\href{http://arxiv.org/abs/#1}%
{\tt arXiv:\penalty -100\unskip#1}}

\def\MR#1{\relax\ifhmode\unskip\qua\fi
\href{https://mathscinet.ams.org/mathscinet-getitem?mr=#1}{\tt MR#1}}
\def\ZB#1{\relax\ifhmode\unskip\qua\fi
\href{https://zbmath.org/?q=an:#1}{\tt Zbl\:#1}}
\def\xox#1{\csname xx#1\endcsname}

\renewenvironment{thebibliography}[1]{
  \begin{oldthebibliography}{ABC12}\small
    \setlength{\itemsep}{.5ex}
    \setlength{\parskip}{0em}
}
{
  \end{oldthebibliography}
}

\newcommand{\tb}{\operatorname{tb}}
\newcommand{\rot}{\operatorname{rot}}
\newcommand{\TB}{\overline{\operatorname{tb}}}

\newcommand{\Peak}{\mathcal P}
\newcommand{\MinSpec}{\mathcal M}

\newtheoremstyle{thm}{}{}{\itshape}{}{\bfseries}{}{ }{} %Thereom style
\newtheoremstyle{definition}{}{}{}{}{\bfseries}{}{ }{} %Definition style

\theoremstyle{thm}
\newtheorem{Theorem}{Theorem}[section]
\newtheorem{theorem}[Theorem]{Theorem}

\newtheorem{proposition}[Theorem]{Proposition}
\newtheorem{corollary}[Theorem]{Corollary}

\theoremstyle{definition}
\newtheorem{definition}[Theorem]{Definition}
\newtheorem{remark}[Theorem]{Remark}

\numberwithin{equation}{section}

\definecolor{amaranth}{rgb}{0.9, 0.17, 0.31}
\definecolor{dartmouthgreen}{rgb}{0.05, 0.5, 0.06}

\begin{document}

%%%%%%%%%%%%%%%%%%%%%%%%%%%%% Title and authors %%%%%%%%%%%%%%%%%%%%%%%%%%%%%%%%%%%%

\title{Monotone simplification of grid diagrams}

\author{Chun-Sheng Hsueh}
\address{Department of Mathematics, National Taiwan University, Taipei 10617, Taiwan}
\email{chunshenghsueh@ntu.edu.tw}

\author{Marc Kegel}
\address{Universidad de Sevilla,
Avda.\ Reina Mercedes s/n,
41012 Sevilla, Spain}
\email{kegelmarc87@gmail.com}

%%%%%%%%%%%%%%%%%%%%%%%%%%%%% Abstract %%%%%%%%%%%%%%%%%%%%%%%%%%%%%%%%%%%%

\date{\today} % date on first page

\begin{abstract}
    Dynnikov proved in seminal work that every grid diagram of the unknot can be monotonically simplified to the minimal grid diagram. In this short note, we use work of Dynnikov and Prasolov to make the observation that this phenomenon can be related to the Legendrian mountain ranges of the underlying smooth knot types. More precisely, every grid diagram of a smooth knot $K$ monotonically simplifies to a minimal grid diagram if and only if every nondestabilizable Legendrian representative of $K$ and its mirror $-K$ has maximal Thurston--Bennequin invariant in its smooth knot type. 
    We use this result to give examples of grid diagrams that do not monotonically simplify and to show that every grid diagram of a twist knot or a torus knot does monotonically simplify.
\end{abstract}


\makeatletter
\@namedef{subjclassname@2020}{%
 \textup{2020} Mathematics Subject Classification}
\makeatother%For 2020

 % Mathematical subject classification
%   57K10  	Knot theory
%	53D10  	Contact manifolds (general theory)

\maketitle

\section{Introduction}
Cromwell~\cite{Cromwell} proved that every link in $S^3$ can be represented via a grid diagram. 
Grid diagrams are closely related to arc presentations and front projections of Legendrian knots in the standard contact three-sphere $(S^3,\xi_{\mathrm{std}})$, see for example~\cite{DP, Matsuda, MatsudaMenasco, NgThurston, OST}. In particular, any grid diagram determines a Legendrian representative of the underlying smooth knot by interpreting the grid as a front projection; see Section~\ref{sec: legendrian} for details. 

Cromwell~\cite{Cromwell} also provided a complete set of moves connecting any two grid diagrams of a link: cyclic permutations, exchange moves, stabilizations, and destabilizations. The first two moves preserve the size of the grid, whereas stabilizations and destabilizations increase and decrease it by one, respectively. 
We say a grid diagram can be \emph{monotonically simplified} if it can be transformed into a grid diagram of minimal size through a sequence of cyclic permutations, exchange moves, and destabilizations, without using stabilizations.
In seminal work, Dynnikov~\cite{Dynnikov} proved that every grid diagram of the unknot can be monotonically simplified. 

\subsection{Monotonic simplification and Legendrian mountain ranges}

In our following main result, we use the work of Dynnikov and Prasolov~\cite{DP} to give a criterion in terms of the Legendrian mountain range of a smooth knot to determine when every of its grid diagrams monotonically simplifies.

\begin{theorem}\label{thm:characterization}
Let $K$ be a knot. Then the following are equivalent.
\begin{enumerate}
    \item Every grid diagram of $K$ monotonically simplifies to a minimal grid.
    \item Every nondestabilizable Legendrian representative of $K$ and its mirror $-K$ has maximal Thurston--Bennequin invariant in its smooth knot type. 
\end{enumerate} 
\end{theorem}

Theorem~\ref{thm:characterization} is a special case of the more technical Theorem~\ref{thm:generalization_main} below. In Section~\ref{sec:mon_Leg_simpl} we will also explain that this theorem is constructive, i.e.\ if we have a grid diagram that does not monotonically simplify, we also get a nondestabilizable Legendrian representative of $K$ or $-K$ with non-maximal Thurston--Bennequin invariant, and conversely any such Legendrian knot yields a grid diagram that does not monotonically simplify.

\subsection{Grid diagrams that do not monotonically simplify}

We can use Theorem~\ref{thm:characterization} to obtain results about Legendrian knots by studying grid diagrams as already done in the work of Dynnikov--Prasolov~\cite{DP,DP2,DP3,DP4,DP6,DP7,DP8, DS,PS}. But conversely, we can also use our understanding of Legendrian mountain ranges to get results about grid diagrams of smooth knots. 

\begin{figure}[htbp]
    \centering
    \includegraphics[height=4.5cm]{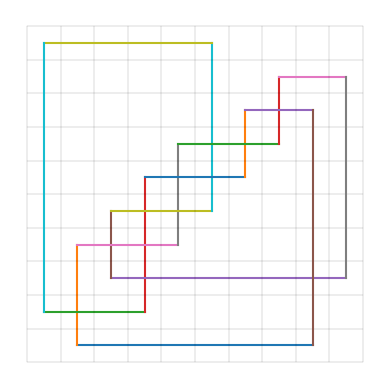}
    \caption{A grid diagram which does not monotonically simplify.}
    \label{fig:K10n27-grid10}
\end{figure}

\begin{corollary}\label{cor:non_simpl}
    The knot $K10n27$ has minimal grid size $9$, but the grid diagram of size $10$ shown in Figure~\ref{fig:K10n27-grid10} does not monotonically simplify to a minimal grid.
\end{corollary}

In Section~\ref{sec:non_dest} we explain how Corollary~\ref{cor:non_simpl} follows from our main theorem and the results from the Legendrian knot atlas~\cite{CN_Leg_knot_atlas}, cf.~\cite{PS_atlas,LSULegendrianAtlas}. In~\cite{data}, we will also give a direct computational proof of Corollary~\ref{cor:non_simpl} using GridPy~\cite{BC24}. In addition, we will show that all grid diagrams of size at most seven are either of minimal size or a stabilization, i.e.\ can be monotonically simplified. We also mention that a grid diagram monotonically simplifies if and only if its $(\pi/2)$-rotation does. In Corollary~\ref{cor:non_simpl}, it is straightforward to see that a single stabilization yields a grid that can be monotonically simplified. The following corollary shows that the number of stabilizations needed to reach a monotonically simplifiable grid is not universally bounded.

\begin{corollary}\label{cor:unbounded}
    There exists a family of grid diagrams of prime knots that cannot be monotonically simplified such that the difference between their grid size and the minimal grid size of the underlying smooth knot type becomes arbitrarily large.
\end{corollary}

\subsection{Smooth knots for which every grid diagram monotonically simplifies}

Classifications of Legendrian knots~\cite{EH01, ENV} immediately give large classes of examples of knots $K$, for which every nondestabilizable Legendrian representative of $K$ and $-K$ has maximal Thurston--Bennequin numbers, and hence every grid diagram monotonically simplifies. 

\begin{corollary}\label{cor:twist_torus}
    Every grid diagram of a torus knot or a twist knot monotonically simplifies to a grid of minimal size.
\end{corollary}

As an application, we see that if $K$ is a torus knot or a twist knot (or any other knot for which every grid diagram monotonically simplifies), then there exists a conceptually simple algorithm that takes as input a grid diagram and decides whether the diagram represents $K$. We refer to Remark~\ref{rem:recognition_algorithm} for the details.

\begin{corollary}\label{cor:connected_sum}
For knots $K_1$ and $K_2$, every grid diagram of their connected sum $K_1\#K_2$ monotonically simplifies if and only if every grid diagram of $K_1$ and $K_2$ monotonically simplifies. 
\end{corollary}

\subsection{Other related work about grid diagrams}

Dynnikov also showed that any grid diagram of a composite knot or a split link can be transformed into one in which the composite or split structure, respectively, is visible, through a sequence of grid diagrams related by Cromwell moves and having monotonically decreasing grid sizes~\cite{Dynnikov}. In contrast, there are grid diagrams of satellite knots that can only be transformed to a satellite diagram by a sequence of Cromwell moves that include stabilizations~\cite{Kazantsev, Ketchell}.

Tabulations of minimal grid diagrams can be found in~\cite{minimal_grids,minimal_grids1,minimal_grids2,minimal_grids3,minimal_grids4}.

 Petal diagrams~\cite{petal} are closely related to a class of arc presentations with extra constraints. A complete set of moves was introduced in~\cite{petal_moves}. In this setting, monotone simplification fails even for petal diagrams of the unknot~\cite{petal_monotonicity}.
A graph whose vertices consist of grid diagrams that are connected by an edge if there is a single move between them is studied in~\cite{grid_graph}.

\subsection*{Code and data}
The code and additional data are available at~\cite{data}.

\subsection*{Statement on AI use}
After developing the mathematical ideas, we have used ChatGPT 5.6 Sol to generate preliminary proof sketches, which we have subsequently substantially reorganized and rewritten. We have used ChatGPT 6 Astra to aid our understanding and interpretation of~\cite{DP}. We also used ChatGPT 6.2 Astra to revise the manuscript and to create Figure~\ref{fig:mountain_definition} and Figure~\ref{fig:mountain}.

\subsection*{Acknowledgements}
We thank Cristina G\'omez Cirera, Juan Gonz\'alez-Meneses, L\'eo Mousseau, and Marithania Silvero for useful initial discussions during a visit by CSH and L\'eo Mousseau to the IMUS (Instituto de Matem\'aticas de la Universidad de Sevilla) in November 2025. Moreover, we are grateful to Maxim Prasolov for a beautiful set of lectures and discussions about Legendrian knots and grid diagrams during the workshop on \textit{Algorithms in contact topology} which took place in September 2026 at the IMUS. The discussions at both events were crucial for the development of this article.

Although most final arguments of this article are noncomputational, the surrounding search relied heavily on GridPyM~\cite{BC24} and the Legendrian knot atlases~\cite{LSULegendrianAtlas,CN_Leg_knot_atlas,PS_atlas}. We also use SnapPy~\cite{SnapPy}, Regina~\cite{regina}, SageMath~\cite{Sage}, GridLink~\cite{GridLink}, and KLO~\cite{KLO}. We acknowledge that this project would not have been possible without these programs and data, and we thank the developers for making these freely available. Figures~\ref{fig:K10n27-grid10} and~\ref{fig:more_grids} were created using GridPy~\cite{BC24}.

\subsection*{Grant support}
The workshop was supported by the IMUS and the IMUS-Maria de Maeztu grant CEX2024-001517-M - Apoyo a Unidades de Excelencia María de Maeztu, funded by MICIU/AEI/10.13\-039/501100011033.
CSH is supported by the National Science and Technology Council, Taiwan, under Grant 115-2811-M-002-159.
MK is supported by a Ram\'on y Cajal grant (RYC2023-043251-I) and by the project PID2024-157173NB-I00 funded by MCIN/AEI/10.13\-039/501100011033, ESF+ and FEDER, EU; and by a VII Plan Propio de Investigación y Transferencia (SOL2025-36103) of the University of Sevilla.

%%%%%%%%%%%%%%%%%%%%%%%%%%%%%%%%%%%%%%%%%%%%%%%%%%%%%%%%%%%%%%%%%%%%%%%%%%%%%%%%%%%%%%%%

\section{Grid diagrams and Legendrian knots}\label{sec: legendrian}

In this section, we recall the relationship between grid diagrams and Legendrian knots.
Here and in the rest of this article, we consider grids in the plane. Alternatively, one can also consider grids on a torus. In the latter case, cyclic permutations are not needed. A natural complexity of a grid diagram $R$ is its \emph{grid size} $\alpha(R)$, defined as the number of vertical (or equivalently horizontal) segments of the grid $R$. The minimum grid size among all grid diagrams representing a link $L$ is called the \emph{arc index} of $L$, denoted by $\alpha(L)$~\cite{CromwellNutt}.

\begin{figure}[htbp]
    \centering
    \def\svgwidth{0.5\columnwidth}
	%% Creator: Inkscape 1.3 (0e150ed6c4, 2023-07-21), www.inkscape.org
%% PDF/EPS/PS + LaTeX output extension by Johan Engelen, 2010
%% Accompanies image file 'grid_to_front.pdf' (pdf, eps, ps)
%%
%% To include the image in your LaTeX document, write
%%   \input{<filename>.pdf_tex}
%%  instead of
%%   \includegraphics{<filename>.pdf}
%% To scale the image, write
%%   \def\svgwidth{<desired width>}
%%   \input{<filename>.pdf_tex}
%%  instead of
%%   \includegraphics[width=<desired width>]{<filename>.pdf}
%%
%% Images with a different path to the parent latex file can
%% be accessed with the `import' package (which may need to be
%% installed) using
%%   \usepackage{import}
%% in the preamble, and then including the image with
%%   \import{<path to file>}{<filename>.pdf_tex}
%% Alternatively, one can specify
%%   \graphicspath{{<path to file>/}}
%% 
%% For more information, please see info/svg-inkscape on CTAN:
%%   http://tug.ctan.org/tex-archive/info/svg-inkscape
%%
\begingroup%
  \makeatletter%
  \providecommand\color[2][]{%
    \errmessage{(Inkscape) Color is used for the text in Inkscape, but the package 'color.sty' is not loaded}%
    \renewcommand\color[2][]{}%
  }%
  \providecommand\transparent[1]{%
    \errmessage{(Inkscape) Transparency is used (non-zero) for the text in Inkscape, but the package 'transparent.sty' is not loaded}%
    \renewcommand\transparent[1]{}%
  }%
  \providecommand\rotatebox[2]{#2}%
  \newcommand*\fsize{\dimexpr\f@size pt\relax}%
  \newcommand*\lineheight[1]{\fontsize{\fsize}{#1\fsize}\selectfont}%
  \ifx\svgwidth\undefined%
    \setlength{\unitlength}{587.24216251bp}%
    \ifx\svgscale\undefined%
      \relax%
    \else%
      \setlength{\unitlength}{\unitlength * \real{\svgscale}}%
    \fi%
  \else%
    \setlength{\unitlength}{\svgwidth}%
  \fi%
  \global\let\svgwidth\undefined%
  \global\let\svgscale\undefined%
  \makeatother%
  \begin{picture}(1,0.29004392)%
    \lineheight{1}%
    \setlength\tabcolsep{0pt}%
    \put(0,0){\includegraphics[width=\unitlength,page=1]{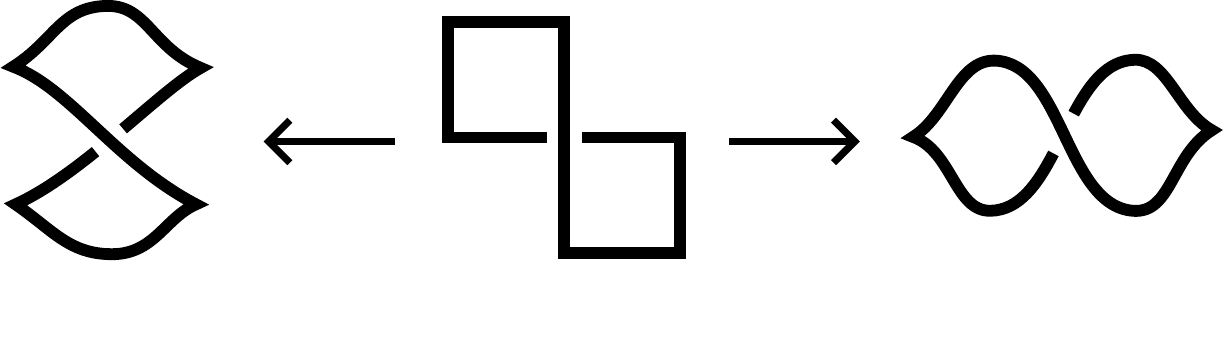}}%
    \put(0.43829144,0.00846964){\color[rgb]{0,0,0}\makebox(0,0)[lt]{\lineheight{1.25}\smash{\begin{tabular}[t]{l}$R$\end{tabular}}}}%
    \put(0.84210954,0.00831638){\color[rgb]{0,0,0}\makebox(0,0)[lt]{\lineheight{1.25}\smash{\begin{tabular}[t]{l}$L_+R$\end{tabular}}}}%
    \put(0.04967111,0.00846949){\color[rgb]{0,0,0}\makebox(0,0)[lt]{\lineheight{1.25}\smash{\begin{tabular}[t]{l}$L_-R$\end{tabular}}}}%
  \end{picture}%
\endgroup%

    \caption{From a grid diagram $R$ of $K$ to Legendrian representatives $L_+R$ and $L_-R$ of $K$ and $-K$, respectively.}
    \label{fig:grid_to_front}
\end{figure}
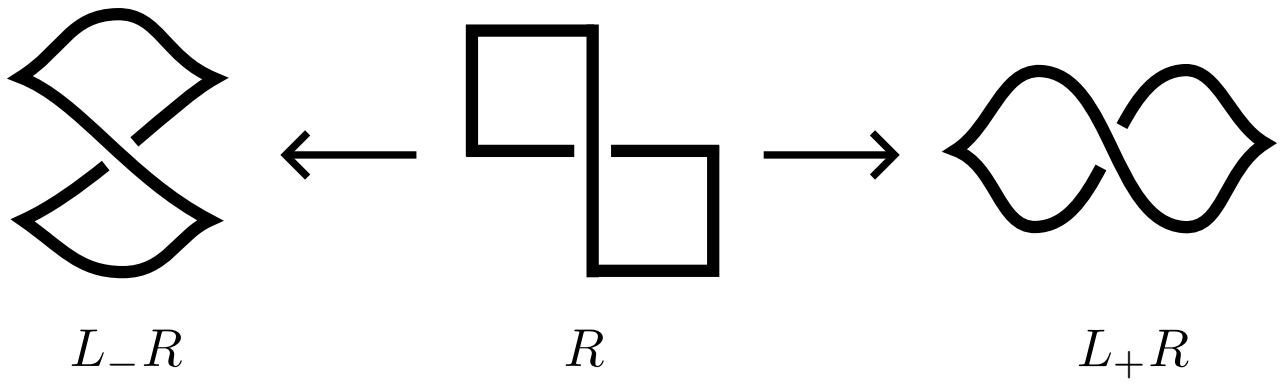

Let $R$ be a grid diagram representing $K$. We write $L_+R$ for the Legendrian knot in $(S^3,\xi_{std})$ represented by the front projection obtained from $R$ by a $\frac{\pi}{4}$-counterclockwise turn. Let $L_-R$ denote the Legendrian knot, which topologically represents the mirror $-K$, given by the front projection obtained by rotating $R$ in the clockwise direction by $\frac{\pi}{4}$ and changing all the crossings. The right-angled corners in a grid diagram are either smoothed out or replaced with cusps to become a front diagram of a Legendrian knot; see Figure~\ref{fig:grid_to_front} and~\cite{DP, DP2, OST}.

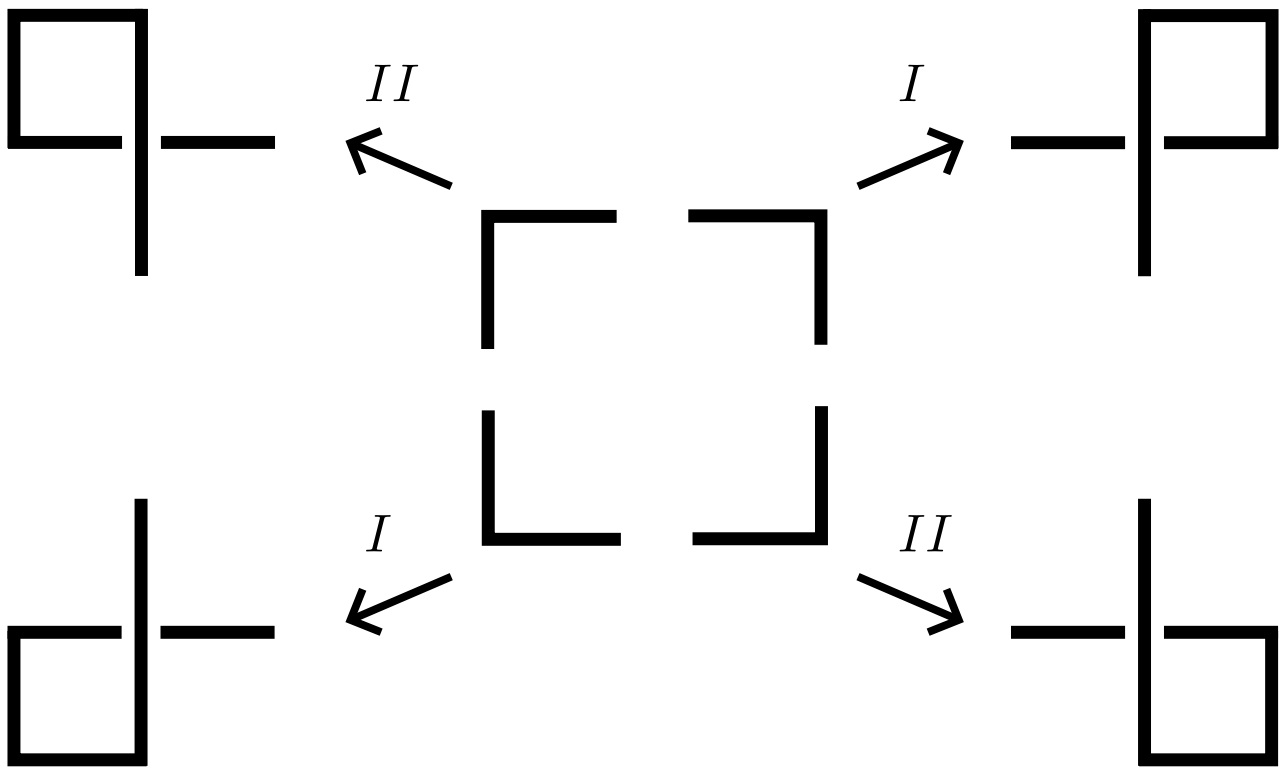
\begin{figure}[htbp]
    \centering
    \def\svgwidth{0.5\columnwidth}
	%% Creator: Inkscape 1.3 (0e150ed6c4, 2023-07-21), www.inkscape.org
%% PDF/EPS/PS + LaTeX output extension by Johan Engelen, 2010
%% Accompanies image file 'grid_stab.pdf' (pdf, eps, ps)
%%
%% To include the image in your LaTeX document, write
%%   \input{<filename>.pdf_tex}
%%  instead of
%%   \includegraphics{<filename>.pdf}
%% To scale the image, write
%%   \def\svgwidth{<desired width>}
%%   \input{<filename>.pdf_tex}
%%  instead of
%%   \includegraphics[width=<desired width>]{<filename>.pdf}
%%
%% Images with a different path to the parent latex file can
%% be accessed with the `import' package (which may need to be
%% installed) using
%%   \usepackage{import}
%% in the preamble, and then including the image with
%%   \import{<path to file>}{<filename>.pdf_tex}
%% Alternatively, one can specify
%%   \graphicspath{{<path to file>/}}
%% 
%% For more information, please see info/svg-inkscape on CTAN:
%%   http://tug.ctan.org/tex-archive/info/svg-inkscape
%%
\begingroup%
  \makeatletter%
  \providecommand\color[2][]{%
    \errmessage{(Inkscape) Color is used for the text in Inkscape, but the package 'color.sty' is not loaded}%
    \renewcommand\color[2][]{}%
  }%
  \providecommand\transparent[1]{%
    \errmessage{(Inkscape) Transparency is used (non-zero) for the text in Inkscape, but the package 'transparent.sty' is not loaded}%
    \renewcommand\transparent[1]{}%
  }%
  \providecommand\rotatebox[2]{#2}%
  \newcommand*\fsize{\dimexpr\f@size pt\relax}%
  \newcommand*\lineheight[1]{\fontsize{\fsize}{#1\fsize}\selectfont}%
  \ifx\svgwidth\undefined%
    \setlength{\unitlength}{555.88069405bp}%
    \ifx\svgscale\undefined%
      \relax%
    \else%
      \setlength{\unitlength}{\unitlength * \real{\svgscale}}%
    \fi%
  \else%
    \setlength{\unitlength}{\svgwidth}%
  \fi%
  \global\let\svgwidth\undefined%
  \global\let\svgscale\undefined%
  \makeatother%
  \begin{picture}(1,0.59592613)%
    \lineheight{1}%
    \setlength\tabcolsep{0pt}%
    \put(0,0){\includegraphics[width=\unitlength,page=1]{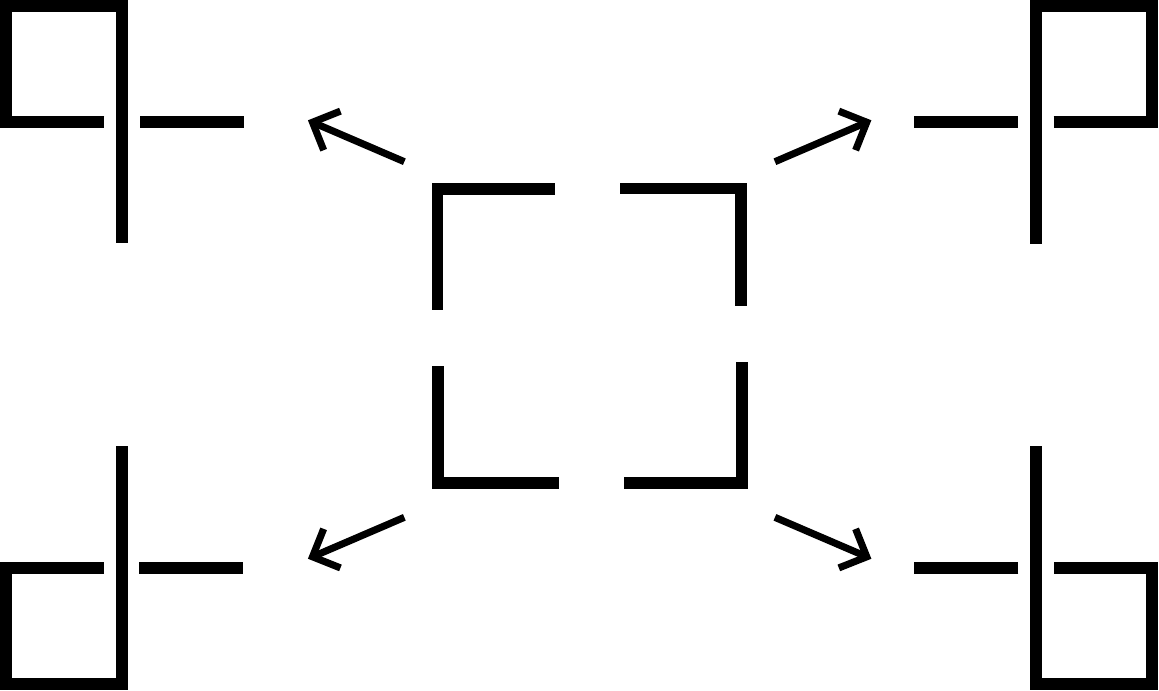}}%
    \put(0.2807154,0.5233436){\color[rgb]{0,0,0}\makebox(0,0)[lt]{\lineheight{1.25}\smash{\begin{tabular}[t]{l}$II$\end{tabular}}}}%
    \put(0.70053606,0.1690834){\color[rgb]{0,0,0}\makebox(0,0)[lt]{\lineheight{1.25}\smash{\begin{tabular}[t]{l}$II$\end{tabular}}}}%
    \put(0.7005373,0.52334227){\color[rgb]{0,0,0}\makebox(0,0)[lt]{\lineheight{1.25}\smash{\begin{tabular}[t]{l}$I$\end{tabular}}}}%
    \put(0.28071451,0.16908441){\color[rgb]{0,0,0}\makebox(0,0)[lt]{\lineheight{1.25}\smash{\begin{tabular}[t]{l}$I$\end{tabular}}}}%
  \end{picture}%
\endgroup%

    \caption{Stabilizations of a grid diagram.}
    \label{fig:grid_stab}
\end{figure}

We distinguish two types of stabilizations, as shown in Figure~\ref{fig:grid_stab}. Type I stabilizations are also called northeast and southwest stabilizations, while type II stabilizations are called northwest and southeast stabilizations, following the terminology of~\cite{OST}. The Legendrian knot \(L_{+}R\) is determined by \(R\) up to type II stabilizations, cyclic permutations, and exchange moves. Similarly, the Legendrian knot \(L_{-}R\) is determined by \(R\) up to type I stabilizations, cyclic permutations, and exchange moves. Under the above correspondence, type I stabilizations correspond to Legendrian stabilizations of \(L_+R\), whereas type II stabilizations correspond to Legendrian stabilizations of \(L_-R\).

A formula to compute the Thurston--Bennequin number is given in~\cite[Proposition~3.5.9]{Geiges}. In particular, we have
\begin{align*}
    \tb(L_+R)&=\omega(R)-\frac{1}{2}(\#NW+\#SE)\text{ and}\\
    \tb(L_-R)&=\omega(R)-\frac{1}{2}(\#NE+\#SW),    
\end{align*}
where $\omega(R)$ is the writhe of the knot diagram obtained by the grid diagram and $\#NW$ (resp.\ \#SE, \#NE, or \#SW) is the number of right-angled corners of $R$ pointing northwest (resp.\ southeast, northeast, or southwest). The sum $\#NW+\#SE$ (resp.\ \#NE+\#SW) is equivalent to the total number of cusps in the front projection of $L_+R$ (resp.\ $L_-R$).

Similarly, there is a formula for the rotation number~\cite[Proposition~3.5.19]{Geiges}, given by
\begin{align*}
    \rot(L_+R)&=\frac{1}{2}(\#NW\downarrow+\#SE\downarrow)-\frac{1}{2}(\#NW\uparrow+\#SE\uparrow)\text{ and}\\
    \rot(L_-R)&=\frac{1}{2}(\#NE\downarrow+\#SW\downarrow)-\frac{1}{2}(\#NE\uparrow+\#SW\uparrow).    
\end{align*}
The rotation number depends, up to sign, on the orientation of the knot. For a chosen orientation, $\uparrow$ and $\downarrow$ indicate that the corner is oriented upwards and downwards, respectively, e.g.\ $\#NW\uparrow$ is the number of corners pointing northwest and oriented upwards.

For a smooth knot type $K$, we write $\TB(K)$ for the maximal Thurston--Bennequin invariant of a Legendrian representative of $K$. 
Given a Legendrian representative $L$ and a grid diagram $R$ of a knot $K$, let $$\delta_{\tb}(L)=\TB(K)-\tb(L)\,,\quad\text{and}\quad \delta_{\alpha}(R)=\alpha(R)-\alpha(K)\,.$$

The following definitions are useful to put our main theorems in a wider context.

\begin{definition}\label{def:specturm}
The \emph{local minimum spectrum} of a knot $K$ is given by
    \begin{align*}
        \MinSpec(K)
        = \Bigg\{
        \delta_\alpha(R) \;\Bigg|\;
        \begin{aligned}
        &R \text{ is a grid diagram of $K$ and}\\
        &R \text{ cannot be monotonically simplified}
        \end{aligned}
        \Bigg\}
        \cup \{0\}\,,
        \end{align*}
            and the \emph{local peak spectrum} of $K$ by
        \begin{align*}
        \Peak(K)
        = \Bigg\{
        \delta_{\tb}(L) \;\Bigg|\;
        \begin{aligned}
        &L \text{ is a Legendrian representative of $K$ and }\\
        &L \text{ is nondestabilizable}
        \end{aligned}
        \Bigg\}\,.
    \end{align*}
\end{definition}

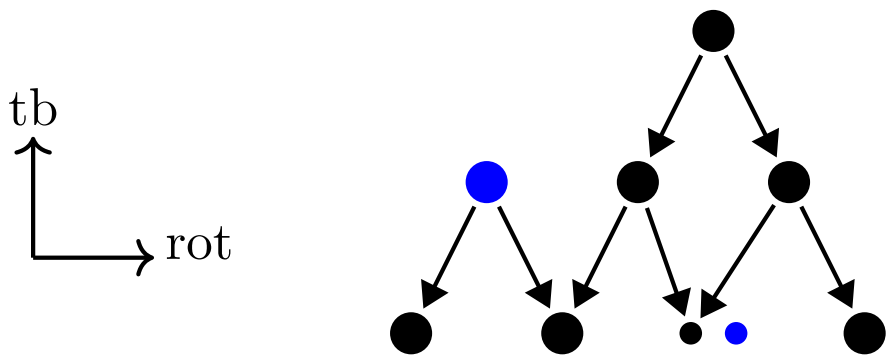
\begin{figure}[ht]
    \centering
    \begin{tikzpicture}[
        point/.style={circle, fill=black, inner sep=2.8pt},
        smallpoint/.style={circle, fill=black, inner sep=1.5pt},
    bluepoint/.style={circle, fill=blue, inner sep=2.8pt},
    smallbluepoint/.style={circle, fill=blue, inner sep=1.5pt},
        arrow/.style={
            -{Triangle},
            thick,
            shorten <=1pt,
            shorten >=1pt
        }
    ]
    
    % Top row
    \node[point] (G) at (5.5,3) {};
    
    % Second row
    \node[bluepoint] (I) at (4,2) {};
    \node[point] (J) at (5,2) {};
    \node[point] (K) at (6,2) {};
    
    % Third row
    \node[point] (N) at (3.5,1) {};
    \node[point] (O) at (4.5,1) {};
    %\node[point] (P) at (5.5,1) {};
    \node[smallpoint] (P1) at (5.35,1) {};
    \node[smallbluepoint] (P2) at (5.65,1) {};
    \node[point] (Q) at (6.5,1) {};
    
    % Arrows
    \draw[arrow] (G)--(J);
    \draw[arrow] (G)--(K);
    
    \draw[arrow] (I)--(N);
    \draw[arrow] (I)--(O);
    \draw[arrow] (J)--(O);
    % \draw[arrow] (J)--(P);
    % \draw[arrow] (K)--(P);
    \draw[arrow] (J)--(P1);
    \draw[arrow] (K)--(P1);
    \draw[arrow] (K)--(Q);

    % Coordinate system
    \draw[->, thick] (1,1.5) -- (1.8,1.5);
    \draw[->, thick] (1,1.5) -- (1,2.3);
    \node at (2.1,1.6) {$\rot$};
    \node at (1,2.5) {$\tb$};
    
    \end{tikzpicture}
    \caption{The two small points correspond to different Legendrian representatives with the same classical invariants. Non-maximal peaks are colored blue.}
    \label{fig:mountain_definition}
\end{figure}

The plot of all possible classical invariants of Legendrian representatives of a fixed smooth knot type is called its \emph{Legendrian mountain range}. If there are multiple Legendrian representatives with the same classical invariants, then each of them is indicated by a point, as shown in Figure~\ref{fig:mountain_definition}. An arrow between two points in the mountain range, from $(\tb,\rot)$ to $(\tb-1,\rot\pm1)$, is drawn if and only if a stabilization is possible. A point in the mountain range and its corresponding Legendrian representative with the prescribed classical invariants are called a \emph{peak} if the Legendrian representative is not a stabilization, i.e.\ no arrows are pointing at it. A peak is \emph{maximal} if the Thurston--Bennequin number realizes the maximal Thurston--Bennequin number of the smooth knot type.

\begin{proposition}[Dynnikov--Prasolov~{\cite[Corollaries~1 and~3]{DP}}]\label{prop:destab_criterion}
    A grid diagram $R$ of a knot $K$ is nondestabilizable, even after cyclic permutation and exchange moves, if and only if both Legendrian knots $L_+R$ and $L_-R$ are nondestabilizable. Moreover, $\delta_{\alpha}(R)=\delta_{\tb}(L_+R)+\delta_{\tb}(L_-R)$, i.e.\ 
    \begin{equation}\label{eq:delta}
        \alpha(R)-\alpha(K)
        =
        \bigl(\TB(K)-\tb(L_+R)\bigr)
        +
        \bigl(\TB(-K)-\tb(L_-R)\bigr).
    \end{equation}
\end{proposition}

\begin{proof}
    If a grid diagram $R$ admits a type I destabilization, then the Legendrian link $L_+R$ is destabilizable. Conversely, by~\cite[Corollary~1]{DP}, if the Legendrian link $L_+R$ is destabilizable, then after cyclic permutation and exchange moves (i.e.\ without any type II stabilization or destabilization), $R$ becomes type I destabilizable. Similarly, a grid diagram $R$ admits a type II destabilization after cyclic permutation and exchange moves if and only if the Legendrian link $L_-R$ is destabilizable. Consequently, $R$ is destabilizable after cyclic permutation and exchange moves if and only if $L_+R$ or $L_-R$ is destabilizable.

    Let $\alpha(R)$ denote the grid size of $R$, then
    \begin{equation*}\label{eq:DPsum}
      -\alpha(R)=\tb(L_+R)+\tb(L_-R).
    \end{equation*}
    Moreover, a minimal grid realizes maximal Thurston--Bennequin number~\cite{DP}, giving the equality
    \begin{equation*}\label{eq:arcTBintro}
      \alpha(K)=-\TB(K)-\TB(-K).
    \end{equation*}
    The corresponding inequality was first observed by Matsuda~\cite{Matsuda}; equality answers a question of Greene recorded by Ng~\cite{Ng}.
\end{proof}

%%%%%%%%%%%%%%%%%%%%%%%%%%%%%%%%%%%%%%%%%%%%%%%%%%%%%%%%%%%%%%%%%%%%%%%%%%%%%%%%%%%%%%%%

\section{Monotonicity and Legendrian peaks} \label{sec:mon_Leg_simpl}

In this section, we state and prove the generalization of our main theorem.

\begin{proposition}\label{prop:realization}
    Given a knot $K$, there is a grid diagram $R$ of $K$ of size $n$ admitting no monotone simplification if and only if $\delta_{\alpha}(R)=n-\alpha(K)\in\MinSpec(K)$. Moreover, there is a nondestabilizable Legendrian representative $L$ of $K$ with $\tb=m$ if and only if $\delta_{\tb}(L)=\TB(K)-m\in\Peak(K)$.
\end{proposition}

\begin{proof}
    A minimal grid diagram and a maximal $\TB$ Legendrian representative of $K$ correspond to the zero element in $\MinSpec(K)$ and $\Peak(K)$, respectively.
    
    There is a natural surjection from the set of grid diagrams of $K$ that cannot be monotonically simplified onto $\MinSpec(K)\setminus\{0\}$, given by
    \[
    R \longmapsto \alpha(R)-\alpha(K).
    \]
    
    Similarly, there is a natural surjection from the set of non-maximal peaks of Legendrian representations of
    $K$ onto $\Peak(K)\setminus\{0\}$, given by
    \[
    L \longmapsto \TB(K)-\tb(L).\eqno\qed\]
\renewcommand{\qed}{}
\end{proof}

Now we are ready to state and prove the generalization of Theorem~\ref{thm:characterization}.
    
\begin{theorem}\label{thm:generalization_main}
    For every knot $K$ and its mirror $-K$,
    \begin{equation}\label{eq:sum}
      \MinSpec(K)=\Peak(K)+\Peak(-K).  
    \end{equation}
    In particular, the following are equivalent.
\begin{enumerate}[(i)]
    \item Every grid diagram of $K$ monotonically simplifies.
    \item $\MinSpec(K)=\{0\}$.
    \item $\Peak(K)=\Peak(-K)=\{0\}$.
    \item Every nondestabilizable Legendrian representative of $K$ and its mirror $-K$ have maximal Thurston--Bennequin numbers.
\end{enumerate}
\end{theorem}
\begin{proof}
    We begin by proving Equation~\ref{eq:sum} and the inclusion
    \[
      \MinSpec(K)\subseteq \Peak(K)+\Peak(-K).
    \]  
    Let $n\in \MinSpec(K)$, by Proposition~\ref{prop:realization} there exists a grid diagram $R$ of size $(n+\alpha(K))$ representing $K$ that cannot be monotonically simplified. In particular, $R$ is nondestabilizable, even after cyclic permutation and exchange moves. By Proposition~\ref{prop:destab_criterion}, $L_+R$ and $L_-R$ are nondestabilizable and $n=\delta_{\tb}(L_+R)+\delta_{\tb}(L_-R)$. By Proposition~\ref{prop:realization}, $\delta_{\tb}(L_+R)\in\Peak(K)$ and $\delta_{\tb}(L_-R)\in\Peak(-K)$. Therefore, $n\in\Peak(K)+\Peak(-K)$.
    
    For the reverse inclusion, suppose $m_{\pm}\in\Peak(\pm K)$, we want to show that $m_+ +m_-\in\MinSpec(K)$. By Proposition~\ref{prop:realization}, there exists nondestabilizable Legendrian knots $L$ and $M$ of smooth knot types $K$ and $-K$, respectively, such that $\delta_{\tb}(L)=m_+$ and $\delta_{\tb}(M)=m_-$. Dynnikov--Prasolov's simultaneous realization theorem~\cite[Theorem~7]{DP} provides a rectangular diagram $R$ such that $L_+R=L$ and $L_-R=M$ as Legendrian knots. Since $L_+R=L$ and $L_-R=M$ are nondestabilizable, Proposition~\ref{prop:destab_criterion} implies that $R$ is nondestabilizable, even after cyclic permutations and exchange moves, and $m_++m_-=\delta_{\tb}(L)+\delta_{\tb}(M)=\delta_{\alpha}(R)$. In particular, $R$ cannot be monotinically simplified, therefore Proposition~\ref{prop:realization} implies that $\delta_{\alpha}(R)\in\MinSpec(K)$.

Finally, we summarize the implications among $(i)$ to $(iv)$ as a flowchart shown in Figure~\ref{fig:flowchart}.
\end{proof}

\begin{figure}[htbp]
    \centering
        \begin{tikzpicture}[
            box/.style={draw, rectangle, rounded corners, minimum width=2.5cm, minimum height=0.7cm, align=center, font=\small},
            label/.style={font=\scriptsize, align=center}
        ]
        
        % Nodes
        \node[] (C1) {$(i)$};
        \node[right=2.8cm of C1] (C2) {$(ii)$};
        \node[right=2.8cm of C2] (C3) {$(iii)$};
        \node[right=2.8cm of C3] (C4) {$(iv)$};
        
        \draw[Implies-Implies, double distance=2pt, thin] (C1) -- (C2) node[midway, above=0cm] {Definition~\ref{def:specturm}};
        \draw[Implies-Implies, double distance=2pt, thin] (C2) -- (C3) node[midway, above=0cm] {Equation~\ref{eq:sum}};
        \draw[Implies-Implies, double distance=2pt, thin] (C3) -- (C4) node[midway, above=0cm] {Definition~\ref{def:specturm}};
        
        \end{tikzpicture}
     \caption{}
     \label{fig:flowchart}
\end{figure}

\begin{remark}\label{remark:constructive}
     Theorem~\ref{thm:generalization_main} is constructive in the sense that given a grid diagram $R$ that cannot be monotonically simplified, then at least one of the Legendrian knots $L_{+}R$ and $L_{-}R$ is a non-maximal peak. Moreover, if $\delta_{\alpha}(R)=m_++m_-$, where $m_\pm\in\Peak(\pm K)$, then $L_{\pm}R$ is a non-maximal peak with $\delta_{\tb}(L_{\pm}R)=m_{\pm}$ given that $m_\pm>0$. 
     
     The procedure to obtain a non-minimal grid diagram that cannot be destabilized from a given a non-maximal Legendrian peak $L$ is less obvious. One has to choose a front project of $L$ such that the front projection of its mirror knot type obtained by a $\frac{\pi}{2}$-clockwise rotation, replacing cusps with horizontal tangencies and vice versa, and changing the crossings represents a peak $L'$ in the mirror Legendrian mountain range, which is possible by~\cite[Theorem~7]{DP}. Then one obtains a grid diagram $R$ that cannot be monotonically simplified from such a front projection by a $\frac{\pi}{4}$-clockwise rotation and replacing the cusps and horizontal tangencies with right-angled corners. Moreover, $\delta_{\alpha}(R)=\delta_{\tb}(L)+\delta_{\tb}(L')$. 
\end{remark}

%%%%%%%%%%%%%%%%%%%%%%%%%%%%%%%%%%%%%%%%%%%%%%%%%%%%%%%%%%%%%%%%%%%%%%%%%%%%%%%%%%%%%%%%

\section{Knots for which all grid diagrams monotonically simplify}\label{sec:all_grids_simpl}

In this section, we discuss examples of knots for which all of their grid diagrams monotonically simplify.

\begin{proof}[Proof of Corollary~\ref{cor:twist_torus}]
    Eliashberg and Fraser classified Legendrian unknots~\cite{EF}, Etnyre and Honda classified Legendrian torus knots, and the figure-knot~\cite{EH01}, and Etnyre, Ng, and V\'ertesi classified Legendrian twist knots~\cite{ENV}. In particular, their mountain ranges have no non-maximal peaks. Thus, Theorem~\ref{thm:characterization} shows that if $K$ is a torus knot or a twist knot, then every grid diagram of $K$ monotonically simplifies.
\end{proof}

\begin{remark}\label{rem:recognition_algorithm}
    We note that the resolution of the diffeomorphism problem for $3$-manifolds gives a simple way to algorithmically detect every knot~\cite{Kuperberg}. Corollary~\ref{cor:twist_torus} gives an alternative and conceptually very simple way to recognize any torus knot or twist knot. The algorithm works as follows.

    Let $K$ be a knot for which every grid diagram monotonically simplifies, for example, a twist knot or a torus knot. Since there exist only finitely many grid diagrams of a given size, there exists a finite list of minimal grid diagrams $\{R_1,\ldots,R_k\}$ that represent $K$. Then our algorithm constructs first a grid diagram $R$ of the input knot $K'$. Then it monotonically simplifies $R$ to a non-simplifiable grid diagram $R_0$. (Since grid diagrams of a given size are finite and for every grid diagram there are only finitely many possibilities to perform destabilizations, exchange moves and cyclic permutations, this step will always terminate.) Then $K'$ is isotopic to $K$ if and only if $R_0$ is contained in the list $\{R_1,\ldots,R_k\}$.
\end{remark}

Next, we will discuss how this property behaves under taking connected sum, i.e.\ we will state and prove a generalization of Corollary~\ref{cor:connected_sum}.

\begin{corollary}\label{cor:connected_sum_extended}
For any knots $K_1$ and $K_2$, every grid diagram of their connected sum $K_1\#K_2$ monotonically simplifies if and only if every grid diagram of $K_1$ and $K_2$ monotonically simplifies. Moreover,
$$\MinSpec(K_1\#K_2)=\MinSpec(K_1)+\MinSpec(K_2).$$
\end{corollary}

\begin{proof}
    Let $K=K_1\#K_2$ be a connected sum of two knots $K_1$ and $K_2$, and let $L=L_1\#L_2$ be a Legendrian connected sum, where $L_1$ and $L_2$ are any Legendrian representatives of $K_1$ and $K_2$, respectively. The standard formulas
    \begin{equation*}\label{eq:tbsum}
      \tb(L_1\#L_2)=\tb(L_1)+\tb(L_2)+1
    \end{equation*}
    and
    \begin{equation*}\label{eq:TBsum}
      \TB(K_1\#K_2)=\TB(K_1)+\TB(K_2)+1,
    \end{equation*}
    the latter due to Etnyre--Honda~\cite{EHsum}, imply that $\delta_{\tb}$ is additive under connected sum:    \begin{equation*}\label{eq:legendrian-defect-sum}
    \TB(K_1\#K_2)-\tb(L_1\#L_2)
    =
    \bigl(\TB(K_1)-\tb(L_1)\bigr)
    +
    \bigl(\TB(K_2)-\tb(L_2)\bigr).
    \end{equation*}
    By Etnyre--Honda~\cite{EHsum}, the Legendrian link $L$ is nondestabilizable if and only if $L_1$ and $L_2$ are nondestabilizable. Hence, $$\Peak(K_1\#K_2)=\Peak(K_1)+\Peak(K_2).$$
    Consequently,
    \begin{align*}
    \MinSpec(K_1\#K_2)
    &=
    \Peak(K_1\#K_2)+\Peak((K_1\#K_2)^*)\\
    &=
    \Peak(K_1\#K_2)+\Peak(K_1^*\#K_2^*)\\
    &=
    \Peak(K_1)+\Peak(K_2)+\Peak(K_1^*)+\Peak(K_2^*)\\
    &=
    \MinSpec(K_1)+\MinSpec(K_2).\qedhere
    \end{align*}
\end{proof}

%%%%%%%%%%%%%%%%%%%%%%%%%%%%%%%%%%%%%%%%%%%%%%%%%%%%%%%%%%%%%%%%%%%%%%%%%%%%%%%%%%%%%%%%

\section{Non-minimal grid diagrams that do not monotonically simplify}\label{sec:non_dest}

In this section, we will discuss non-minimal grid diagrams that do not monotonically simplify. In particular, we will prove Corollaries~\ref{cor:non_simpl} and~\ref{cor:unbounded}. We start by showing that the non-minimal grid diagram from Figure~\ref{fig:K10n27-grid10} does not monotonically simplify.

\begin{figure}[htbp]
    \centering
    \begin{tikzpicture}[
    point/.style={circle, fill=black, inner sep=2.8pt},
    arrow/.style={
    	-{Triangle},
    thick,
    shorten <=1pt,
    shorten >=1pt
}
]

% First diagram
\node[point] (A) at (0,2) {};
\node[point] (B) at (-1,1) {};
\node[point] (C) at (1,1) {};
\node[point] (D) at (-2,0) {};
\node[point] (E) at (0,0) {};
\node[point] (F) at (2,0) {};

\draw[arrow] (A)--(B);
\draw[arrow] (A)--(C);
\draw[arrow] (B)--(D);
\draw[arrow] (B)--(E);
\draw[arrow] (C)--(E);
\draw[arrow] (C)--(F);

% Second diagram
\node[point] (G) at (5.5,3) {};
\node[point] (H) at (6.5,3) {};

\node[point] (I) at (4,2) {};
\node[point] (J) at (5,2) {};
\node[point] (K) at (6,2) {};
\node[point] (L) at (7,2) {};
\node[point] (M) at (8,2) {a};

\node[point] (N) at (3.5,1) {};
\node[point] (O) at (4.5,1) {};
\node[point] (P) at (5.5,1) {};
\node[point] (Q) at (6.5,1) {};
\node[point] (R) at (7.5,1) {};
\node[point] (S) at (8.5,1) {};

\node[point] (T) at (3,0) {};
\node[point] (U) at (4,0) {};
\node[point] (V) at (5,0) {};
\node[point] (W) at (6,0) {};
\node[point] (X) at (7,0) {};
\node[point] (Y) at (8,0) {};
\node[point] (Z) at (9,0) {};

% Arrows
\draw[arrow] (G)--(J);
\draw[arrow] (G)--(K);
\draw[arrow] (H)--(K);
\draw[arrow] (H)--(L);

\draw[arrow] (I)--(N);
\draw[arrow] (I)--(O);
\draw[arrow] (J)--(O);
\draw[arrow] (J)--(P);
\draw[arrow] (K)--(P);
\draw[arrow] (K)--(Q);
\draw[arrow] (L)--(Q);
\draw[arrow] (L)--(R);
\draw[arrow] (M)--(R);
\draw[arrow] (M)--(S);

\draw[arrow] (N)--(T);
\draw[arrow] (N)--(U);
\draw[arrow] (O)--(U);
\draw[arrow] (O)--(V);
\draw[arrow] (P)--(V);
\draw[arrow] (P)--(W);
\draw[arrow] (Q)--(W);
\draw[arrow] (Q)--(X);
\draw[arrow] (R)--(X);
\draw[arrow] (R)--(Y);
\draw[arrow] (S)--(Y);
\draw[arrow] (S)--(Z);

\end{tikzpicture}
    \caption{Part of the mountain ranges of $-K10n27$ (left) and $K10n27$ (right). The enlarged point has coordinates \((\tb,\rot)=(-17,4)\) and is realized by \(L_+G\).}
    \label{fig:mountain}
\end{figure}
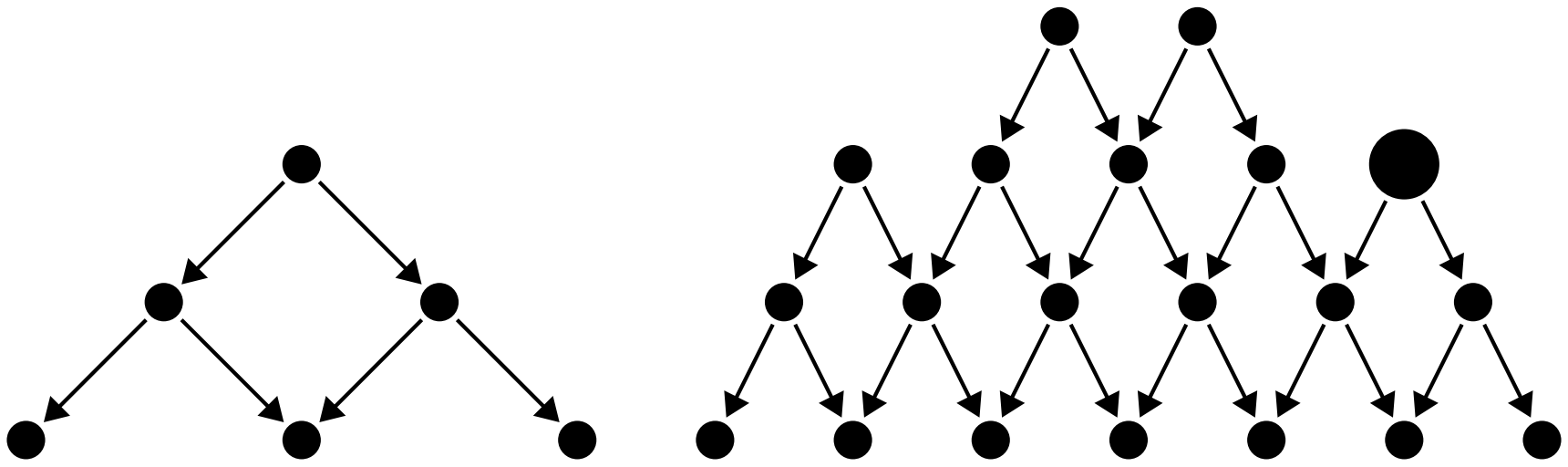

\begin{proof}[Proof of Corollary~\ref{cor:non_simpl}]
    We write $G$ for the grid diagram in Figure~\ref{fig:K10n27-grid10}. It is straightforward to check that it represents $K10n27$, whose arc index is $9$~\cite{knotinfo}. In particular, $G$ is non-minimal and $\delta_{\alpha}(G)=1$.
    By using the formulas from Section~\ref{sec: legendrian}, we compute 
    \begin{align*}
        (\tb(L_+G),\rot(L_+G))=&(-17,4),\\
        (\tb(L_-G),\rot(L_-G))=&(7,0).
    \end{align*}
    Figure~\ref{fig:mountain} shows parts of the mountain ranges of $\pm K10n27$\footnote{In the notation used in~\cite{CN_Leg_knot_atlas}, $-K10n27$ is $10_{139}$.} as provided by~\cite{CN_Leg_knot_atlas}. It follows that both \(L_+G\) and \(L_-G\) are nondestabilizable, with $\delta_{\tb}(L_{+}G)=1$ and $\delta_{\tb}(L_{-}G)=0$. By Remark~\ref{remark:constructive}, $G$ is nondestabilizable even after cyclic permutation and exchange moves.
\end{proof}

\begin{remark} We make a few remarks about Corollary~\ref{cor:non_simpl} and its proof.
\begin{enumerate}
    \item More examples of non-maximal Legendrian representatives that are either proven or conjectured to be nondestabilizable as Legendrian knots can be found in the Legendrian knot atlases~\cite{LSULegendrianAtlas, CN_Leg_knot_atlas, PS_atlas}. For example, the size $10$ grid diagrams shown in Figure~\ref{fig:more_grids} represent the knots $K10n31$\footnote{In the notation used in~\cite{CN_Leg_knot_atlas}, $K10n31$ is $10_{161}$.} and $12n242$, respectively. The arc indices of both knots are $9$, and the top parts of their Legendrian mountain ranges agree with the one of  $K10n27$~\cite{CN_Leg_knot_atlas}. Thus, a similar argument shows that these are grid diagrams that cannot be monotonically simplified.
    \begin{figure}[htbp]
    \centering
    \includegraphics[width=0.32\linewidth]{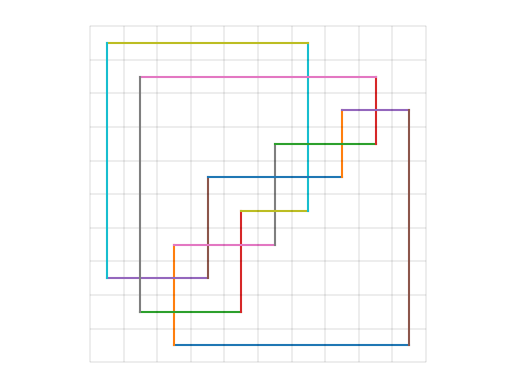}
    \includegraphics[width=0.32\linewidth]{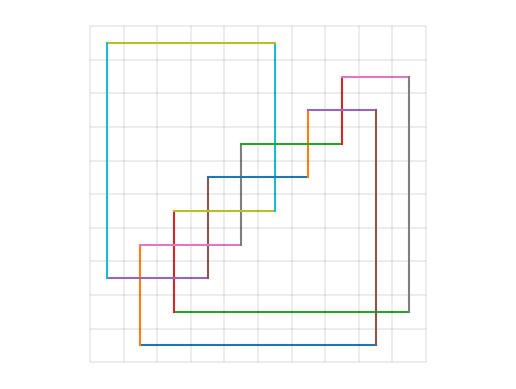}
        \caption{Grid diagrams of $K10n31$ (left) and $12n242$ (right) that does not monotonically simplify.}
    \label{fig:more_grids}
    \end{figure}
    \item Using the useful program \verb|GridPyM|~\cite{BC24}, we can also give a computational proof of Corollary~\ref{cor:non_simpl} by running the following algorithm, which checks if a given grid diagram $G$ can be transformed via cyclic permutations and exchange moves to a destabilizable grid. 
    
    The algorithm begins with the given grid \(G\) of size $10$ and initializes a list \verb|all_grids| containing only the original grid. It then applies \verb|perform_all_moves(G)| to generate all grids obtainable from \(G\) by a single Cromwell move, discarding any grids that is of size $11$. These grids are added to \verb|all_grids|, provided they have not already appeared in the list. The algorithm then repeats this procedure: it applies \verb|perform_all_moves| to every newly obtained grid, again discarding larger grids and adding only previously unseen grids to \verb|all_grids|. We continue this process until no new grids can be generated, so that \verb|all_grids| contains every distinct grid reachable from the original grid under the grid moves that do not increase the grid size. Finally, the algorithm examines each grid in \verb|all_grids| by applying \verb|destabilize_all|, which performs all possible destabilizations. It compares the size of the resulting grid with that of the original grid. If the resulting grid has smaller size, a destabilization is possible, and the algorithm displays both the original grid and its destabilized result before terminating the search. If no such grid is found after examining the entire list, the algorithm concludes that none of the grids generated by this procedure admits a generalized destabilization.

    The implementation of this algorithm together with its results on the grid diagram from Figures~\ref{fig:K10n27-grid10} and~\ref{fig:more_grids} can be found in the accompanying data~\cite{data}.
    \item Running this code on all grids of small size, we also prove in~\cite{data} that up to grid size $7$, all non-minimal grids are destabilizable.
\end{enumerate}    
\end{remark}

\begin{proof}[Proof of Corollary~\ref{cor:unbounded}]
Let \(K\) be the positive trefoil knot in \(S^3\) and let \(K_{(r,s)}\) denote the knot formed by \((r,s)\)-cabling \(K\). By~\cite{ELT}, given a positive integer \(m\), there exists a slope \(s/r\in(1,\infty)\) such that there is a non-destabilizable Legendrian representative $L$ of \(K_{(r,s)}\) with $\delta_{\tb}(L)=m$. We have $\Peak(K_{(r,s)})\subseteq\MinSpec(K_{(r,s)})$, since $0\in\Peak(-K_{(r,s)})$. Hence, there exits a grid diagram $R_m$ of \(K_{(r,s)}\) with $\delta_{\alpha}(R_m)=m$ that cannot be monotonically simplified.
\end{proof}

For non-prime examples, consider $J=K10n27$, the knot given in Corollary~\ref{cor:non_simpl}. Recall that the grid diagram of $J$ shown in Figure~\ref{fig:K10n27-grid10} is non-minimal, nondestabilizable, and of grid size $10$. Hence, $1=10-\alpha(J)\in\MinSpec(J)$. For $m>1$, let $K_m=\#_m J$. Corollary~\ref{cor:connected_sum} yields $m\in
\MinSpec(K_m)$. Hence, there exists a grid diagram $G_m$ of $K_m$ with $\delta_{\alpha}(G_m)=m$ that cannot be monotonically simplified.

\bibliographystyle{myamsalpha}
\bibliography{main}
\end{document}